\documentclass[10pt]{amsart}
\usepackage{amsmath,amssymb,enumerate}
\usepackage[hidelinks]{hyperref}
\hypersetup{pdfauthor={Naoki Endo and Naoyuki Matsuoka}}
\newtheorem{thm}{Theorem}[section]
\newtheorem{lem}[thm]{Lemma}
\newtheorem{cor}[thm]{Corollary}
\newtheorem{prop}[thm]{Proposition}
\theoremstyle{definition}
\newtheorem{defn}[thm]{Definition}
\newtheorem{ex}[thm]{Example}
\newtheorem{rem}[thm]{Remark}
\DeclareMathOperator{\Hom}{Hom}
\DeclareMathOperator{\rank}{rank}
\DeclareMathOperator{\rtype}{r}
\DeclareMathOperator{\Ap}{Ap}
\newcommand{\K}{\mathrm K}
\newcommand{\m}{\mathfrak m}
\newcommand{\N}{\mathbb N}
\newcommand{\Z}{\mathbb Z}
\begin{document}
\title[Goto rings and tensor products]{Goto rings and generalized Gorenstein rings arising from tensor products over a discrete valuation ring}
\author[Naoki Endo]{Naoki Endo}
\address{School of Political Science and Economics, Meiji University, 1-9-1 Eifuku, Suginami-ku, Tokyo 168-8555, Japan}
\email{endo@meiji.ac.jp}
\thanks{The first author was partially supported by JSPS KAKENHI Grant Numbers JP23K03058 and JP26K06773.}
\author[Naoyuki Matsuoka]{Naoyuki Matsuoka}
\address{Department of Mathematics, School of Science and Technology, Meiji University, 1-1-1 Higashi-mita, Tama-ku, Kawasaki 214-8571, Japan}
\email{naomatsu@meiji.ac.jp}
\subjclass[2020]{Primary 13H10; Secondary 13C14, 20M14}
\keywords{Goto ring, generalized Gorenstein ring, canonical ideal, tensor product, numerical semigroup}
\thanks{The second author was partially supported by JSPS KAKENHI Grant Number JP25K06941.}
\thanks{The second author used OpenAI's ChatGPT, including Codex, to discuss mathematical arguments and to assist in drafting and revising the manuscript based on his handwritten research notes and detailed instructions.
OpenAI's Codex and Anthropic's Claude were also used to review the manuscript and check the mathematical arguments and references.
The authors take full responsibility for the content of the manuscript.}
\begin{abstract}
Let $A_1$ and $A_2$ be one-dimensional Cohen--Macaulay local rings finite and free over a discrete valuation ring $V$.
Suppose that the structure maps $V\to A_i$ induce isomorphisms of residue fields.
Suppose further that each $A_i$ admits a fractional canonical ideal containing $A_i$ and contained in its integral closure.
We prove that $A_1\otimes_V A_2$ is a Goto ring if and only if both $A_1$ and $A_2$ are Goto rings.
We also show that the tensor product is generalized Gorenstein if and only if one of the factors is Gorenstein and the other is generalized Gorenstein.
As applications, we consider gluings of numerical semigroups and extensions of numerical semigroup rings associated with finite field extensions.
\end{abstract}
\maketitle

\section{Introduction}
Let $R$ be a Cohen--Macaulay local ring possessing the canonical module $\K_R$.
Then $R$ is a Gorenstein ring if and only if $R\cong\K_R$ as $R$-modules.
One of the purposes of studying almost Gorenstein rings and their generalizations is to stratify Cohen--Macaulay local rings according to the difference between $R$ and $\K_R$.

Suppose that $\dim R=1$ and let $\m$ denote the maximal ideal of $R$.
The notion of an almost Gorenstein ring was introduced by Barucci and Fr\"oberg \cite{BF} for analytically unramified local rings of dimension one and was extended to arbitrary one-dimensional Cohen--Macaulay local rings by Goto, the second author and Phuong \cite{GMP}.
Let us assume that $R$ admits a fractional canonical ideal $K$, that is, an $R$-submodule $K$ of the integral closure $\overline R$ of $R$ in its total ring of fractions $Q(R)$ such that $R\subseteq K$ and $K\cong\K_R$ as $R$-modules.
Then $R$ is almost Gorenstein if and only if $\m K\subseteq R$ \cite[Theorem~3.11]{GMP}.
In other words, $R$ is almost Gorenstein if and only if the cokernel of the inclusion $R\subseteq K$ is a vector space over $R/\m$.

Let $S=R[K]$ be the subring of $\overline R$ generated by $K$ over $R$.
Since $1\in K$, we have $R\subseteq K\subseteq K^2\subseteq\cdots\subseteq S$ and $S=\bigcup_{i\geq1}K^i$.
By \cite[Theorem~3.7]{GMP}, $S=K$ if and only if $R$ is Gorenstein.
Moreover, $R$ is almost Gorenstein but not Gorenstein if and only if $\ell_R(S/K)=1$ \cite[Theorem~3.16]{GMP}, where $\ell_R(-)$ denotes length.
Notice that for such a ring $R$ the length of $K/R$ is $\rtype(R)-1$, where $\rtype(R)$ denotes the Cohen--Macaulay type of $R$, while that of $S/K$ is always one.

The two modules $K/R$ and $S/K$ suggest two ways of generalizing the notion of an almost Gorenstein ring.
Let us first consider the $R$-module $K/R$.
Let $\mathfrak c=R:S$ be the conductor of $R$ in $S$.
Since $\mathfrak c K\subseteq R$, $K/R$ is an $R/\mathfrak c$-module.
Suppose for the moment that $R$ is not Gorenstein. Since $\ell_R(R/\mathfrak c)=\ell_R(S/K)$ \cite[Lemma~4.10]{GK}, $R$ is almost Gorenstein if and only if $\mathfrak c=\m$.
In this case $K/R$ is free over $R/\mathfrak c=R/\m$.
Retaining the freeness of $K/R$ over $R/\mathfrak c$ without requiring that $\mathfrak c=\m$, we are led to the notion of a generalized Gorenstein local ring (GGL ring).
For the general definition we refer the reader to \cite[Definition~3.3]{GK}.
In view of \cite[Theorem~4.11]{GK}, we adopt the following definition in this paper.

\begin{defn}\label{def-ggl}
We say that $R$ is a \emph{GGL ring} if either $R$ is Gorenstein or $K/R$ is free over $R/\mathfrak c$.
\end{defn}

On the other hand, the condition $\ell_R(S/K)=2$ characterizes the class of $2$-almost Gorenstein rings introduced by Chau, Goto, Kumashiro and the second author \cite[Definition~1.3 and Theorem~1.4]{CGKM}.
By the same theorem, this condition is equivalent to saying that $K^2=K^3$ and $\ell_R(K^2/K)=2$.
Thus, whenever $\ell_R(S/K)\leq2$, we have $S=K^2$, or equivalently, $K^2=K^3$.
This is no longer true in general when $\ell_R(S/K)=3$ (see the example following \cite[Proposition~4.2]{E}).
Focusing on the equality $K^2=K^3$, the first author introduced the notion of Goto rings \cite[Definition~3.1]{E}.
In view of \cite[Proposition~4.2]{E}, we adopt the following definition in this paper.

\begin{defn}\label{def-goto}
Let $n\geq0$ be an integer. We say that $R$ is an \emph{$n$-Goto ring} if $K^2=K^3$ and $\ell_R(K^2/K)=n$.
We say that $R$ is a \emph{Goto ring} if it is an $n$-Goto ring for some $n\geq0$.
\end{defn}

Thus the cases $n=0$, $1$ and $2$ correspond respectively to Gorenstein rings, non-Gorenstein almost Gorenstein rings and $2$-almost Gorenstein rings.
In particular, every $1$-Goto ring is a GGL ring.

Let us compare the two conditions in the case where $R$ is not Gorenstein.
Since $\operatorname{Ann}_R(K/R)=R:K$, the $R/\mathfrak c$-module $K/R$ is faithful if and only if $R:K=\mathfrak c$.
By \cite[Lemma~4.9]{GK}, the latter equality is equivalent to $K^2=K^3$.
Thus $R$ is a Goto ring if and only if $K/R$ is faithful over $R/\mathfrak c$, whereas $R$ is a GGL ring if and only if $K/R$ is free over $R/\mathfrak c$.
In particular, every GGL ring in our setting is a Goto ring.

In this paper we are interested in the behavior of these two classes of rings under tensor products over a discrete valuation ring.
In the setting described below, the tensor product is Gorenstein if and only if both factors are Gorenstein (see Lemma~\ref{can}).
Our purpose is to see to what extent this equivalence carries over to Goto rings and GGL rings.

We were led to consider such tensor products by two results on numerical semigroup rings obtained by Kenjiro Taki, a former student of the second author, in his master's thesis.
We state both results.

Let $k$ be a field. By a numerical semigroup we mean a submonoid $H$ of $\N=\{0,1,2,\ldots\}$ with finite complement.
We denote by $k[[H]]$ the subring of $k[[t]]$ consisting of the power series with exponents in $H$.

The first result concerns the gluing of two numerical semigroups.
Let $H_1$ and $H_2$ be numerical semigroups and choose relatively prime positive integers $\lambda_1\in H_1$ and $\lambda_2\in H_2$ such that $\lambda_i$ is not a minimal generator of $H_i$ for $i=1,2$.
The numerical semigroup $H=\{\lambda_2h_1+\lambda_1h_2\mid h_i\in H_i\}$ is called the gluing of $H_1$ and $H_2$ with respect to $\lambda_1,\lambda_2$.
If $k[[H_i]]$ is an $n_i$-Goto ring for $i=1,2$, then $k[[H]]$ is a $(\lambda_2n_1+\lambda_1n_2)$-Goto ring.

The second result concerns a quadratic extension of the coefficient field.
Let $L=k+k\alpha$ be a quadratic extension of $k$, and choose a positive element $a$ of a numerical semigroup $H$.
If $k[[H]]$ is an $n$-Goto ring, then the subring $k[[H]][\alpha t^a]$ of $L[[t]]$ is a $2n$-Goto ring.

The key observation is that both rings can be expressed as tensor products over a discrete valuation ring.
We shall use this observation to recover both results of Taki in a unified manner and to determine when the rings arising from these two constructions are generalized Gorenstein local rings.
In the second construction, we also extend Taki's result to arbitrary finite extensions of the coefficient field.

Let us now describe the construction.
Let $A_1$ and $A_2$ be finite free local algebras over a discrete valuation ring $V$.
Suppose that the structure maps $V\to A_i$ induce isomorphisms of residue fields.
Suppose further that each $A_i$ admits a fractional canonical ideal and set $A=A_1\otimes_V A_2$.
Then $A$ is again a one-dimensional Cohen--Macaulay local ring admitting a fractional canonical ideal (see Section~\ref{proofs}).
Our main results are the following.

\begin{thm}\label{goto}
The ring $A$ is a Goto ring if and only if both $A_1$ and $A_2$ are Goto rings.
Moreover, if $A_i$ is an $n_i$-Goto ring for $i=1,2$, then $A$ is an $n$-Goto ring with $n=n_1\rank_V A_2+n_2\rank_V A_1$.
\end{thm}

\begin{thm}\label{ggl}
The ring $A$ is a GGL ring if and only if, after interchanging $A_1$ and $A_2$ if necessary, $A_1$ is Gorenstein and $A_2$ is a GGL ring.
\end{thm}

If $A_1$ is Gorenstein, the flat local homomorphism $A_2\to A$ has a Gorenstein closed fiber.
In this case the assertions of Theorems~\ref{goto} and \ref{ggl} follow from the results of the first author \cite[Theorem~3.8]{E} and of Goto and Kumashiro \cite[Corollary~4.13]{GK}, respectively.
The difference between the two theorems becomes apparent when neither $A_1$ nor $A_2$ is Gorenstein.
In fact, $A$ is still a Goto ring if both $A_1$ and $A_2$ are Goto rings, whereas $A$ can never be a GGL ring.

Let us now explain how this paper is organized.
We give the proofs of Theorems~\ref{goto} and \ref{ggl} in Section~\ref{proofs}.
In Section~\ref{apps} we show how to recover the two results of Taki and determine when the rings arising from each of the two constructions are GGL rings.

\section{Tensor products over a discrete valuation ring}\label{proofs}
In this section we prove Theorems~\ref{goto} and \ref{ggl}.
Let $V$ be a discrete valuation ring with maximal ideal $xV$ and residue field $k$.
For $i=1,2$, let $(A_i,\m_i)$ be a one-dimensional Cohen--Macaulay local ring and let $V\to A_i$ be a module-finite local homomorphism inducing an isomorphism of residue fields.
Suppose that the image $a_i$ of $x$ in $A_i$ is a non-zerodivisor and that $A_i$ has a fractional canonical ideal $K_i$.
We set
$A=A_1\otimes_V A_2$ and $\lambda_i=\ell_{A_i}(A_i/a_iA_i)$ $(i=1,2)$.
\begin{rem}
If $k$ is infinite and $A_i$ is a complete, generically Gorenstein local ring, the existence of $K_i$ follows from \cite[Corollary~2.9]{GMP}.
\end{rem}

We first note that $A_i$ is a free $V$-module. In fact, every nonzero element of $V$ is of the form $\varepsilon x^j$ with $\varepsilon\in V^\times$ and $j\geq0$. Since $a_i$ is a non-zerodivisor, $A_i$ is torsion-free over $V$. Hence
$\rank_V A_i=\dim_k A_i/a_iA_i=\lambda_i$.
Thus $A$ is free of rank $\lambda_1\lambda_2$ over $V$, and $x$ acts on $A$ as $a_1\otimes1=1\otimes a_2$.
Since $A$ is finite over $V$, every maximal ideal of $A$ contains $xA$.
Moreover, the ideal $(\m_1A+\m_2A)/xA$ of $A/xA=(A_1/a_1A_1)\otimes_k(A_2/a_2A_2)$ is nilpotent and $A/(\m_1A+\m_2A)\cong k$.
Therefore $A$ is a one-dimensional Cohen--Macaulay local ring with maximal ideal $\m_1A+\m_2A$ and residue field $k$.

Let $F=Q(V)$. For $R=A_1,A_2$ or $A$, one has $Q(R)=R\otimes_V F$.
Indeed, $R[1/x]$ is Artinian and every non-zerodivisor of $R$ becomes a unit in it. Thus
$Q(A)=Q(A_1)\otimes_F Q(A_2)$.
Every finite $A_i$-submodule of $Q(A_i)$ containing $A_i$ is free of rank $\lambda_i$ over $V$, since it is torsion-free and becomes $Q(A_i)$ upon inverting $x$.

\begin{lem}\label{can}
The $A$-module $K=K_1\otimes_V K_2$ is a fractional canonical ideal of $A$.
In particular, $\rtype(A)=\rtype(A_1)\rtype(A_2)$.
\end{lem}
\begin{proof}
By the formula for canonical modules under finite extensions of equal dimension \cite[Theorem~3.3.7]{BH}, we get
\[
\K_A\cong\Hom_V(A,V)
\cong\Hom_V(A_1,V)\otimes_V\Hom_V(A_2,V)
\cong K_1\otimes_V K_2.
\]
The middle isomorphism sends $f\otimes g$ on the right to the map $b\otimes c\mapsto f(b)g(c)$ on the left. It is $A$-linear and bijective since both $A_i$ are finite free over $V$.
By flatness over $V$ we have $A\subseteq K\subseteq Q(A)$.
Since the images of $K_1$ and $K_2$ in $Q(A)$ are integral over $A$, we have $K\subseteq\overline A$.
The last assertion follows by taking dimensions over $k$ in the isomorphism
\[
K/(\m_1A+\m_2A)K\cong
(K_1/\m_1K_1)\otimes_k(K_2/\m_2K_2).\qedhere
\]
\end{proof}

\begin{rem}
The formula for $\K_A$ also follows from Strogalov \cite[Theorem~1.5.1]{S}, who treats faithfully flat algebras over a regular ring when one algebra is essentially of finite type.
For the case of a generically perfect quotient of a polynomial ring over $\Z$ tensored with a Cohen--Macaulay ring, see also \cite[Theorem~(3.6)(b)]{BV}.
\end{rem}

For finite $A_i$-submodules $A_i\subseteq I_i\subseteq Q(A_i)$, we regard $I_1\otimes_V I_2$ as a submodule of $Q(A)$.
For every $j\geq1$ we have
$(I_1\otimes_V I_2)^j=I_1^j\otimes_V I_2^j$,
since the products of $j$ pure tensors generate both sides.
We next compute the length of the quotient obtained by enlarging both factors.

\begin{lem}\label{length}
For $i=1,2$, let $A_i\subseteq I_i\subseteq J_i\subseteq Q(A_i)$, where $I_i,J_i$ are finite $A_i$-modules. Then
\[
\ell_A\big((J_1\otimes_V J_2)/(I_1\otimes_V I_2)\big)
=\lambda_2\ell_{A_1}(J_1/I_1)+\lambda_1\ell_{A_2}(J_2/I_2).
\]
\end{lem}
\begin{proof}
Consider the inclusions
$I_1\otimes_V I_2\subseteq J_1\otimes_V I_2\subseteq J_1\otimes_V J_2$.
The successive quotients are $(J_1/I_1)\otimes_V I_2$ and $J_1\otimes_V(J_2/I_2)$ by flatness.
As $V$-modules these are direct sums of $\lambda_2$ copies of $J_1/I_1$ and $\lambda_1$ copies of $J_2/I_2$, respectively.
Since the residue fields are the same, lengths over $A$ and $A_i$ may be computed over $V$.
\end{proof}

We are now in a position to prove Theorem~\ref{goto}.

\begin{proof}[Proof of Theorem~\ref{goto}]
By Lemma~\ref{length} we have, for $j=1,2$,
\[
\ell_A(K^{j+1}/K^j)=
\lambda_2\ell_{A_1}(K_1^{j+1}/K_1^j)+
\lambda_1\ell_{A_2}(K_2^{j+1}/K_2^j).
\]
Taking $j=2$, we see that $K^3=K^2$ if and only if $K_i^3=K_i^2$ for $i=1,2$, since $\lambda_1,\lambda_2>0$.
Taking $j=1$, we get the required formula by Definition~\ref{def-goto}.
\end{proof}

To prove Theorem~\ref{ggl}, we need the following numerical characterization of GGL rings due to Goto and Kumashiro (see \cite[Theorem~4.11 and its proof]{GK}).

\begin{lem}\label{crit}
Let $R$ be a one-dimensional Cohen--Macaulay local ring with a fractional canonical ideal $I$. Then
$\ell_R(I/R)\leq(\rtype(R)-1)\ell_R(R[I]/I)$,
and equality holds if and only if $R$ is a GGL ring.
\end{lem}
\begin{proof}
Set $S=R[I]$ and $\mathfrak c=R:S$.
By \cite[Fact~4.7 and Lemma~4.10]{GK},
\[
\ell_R(S/I)=\ell_R(R/\mathfrak c),\qquad
R=I\ \Longleftrightarrow\ I=S\ \Longleftrightarrow\ R\text{ is Gorenstein}.
\]
Hence we may assume that $R$ is not Gorenstein.
Let $\m$ be the maximal ideal of $R$. Since $S$ is module-finite over $R$, $1\notin\m S$ and hence $1\notin\m I$.
Thus $I/R$ is minimally generated by $\rtype(R)-1$ elements.
Since $\mathfrak c I\subseteq R$, we have an epimorphism
$(R/\mathfrak c)^{\oplus(\rtype(R)-1)}\longrightarrow I/R$.
This gives the inequality, with equality if and only if $I/R$ is free over $R/\mathfrak c$. The assertion follows from Definition~\ref{def-ggl}.
\end{proof}

\begin{proof}[Proof of Theorem~\ref{ggl}]
Put $r_i=\rtype(A_i)$ for $i=1,2$. By Lemma~\ref{can}, we have $\rtype(A)=r_1r_2$.
For $j\gg0$ we have
$A[K]=K^j=K_1^j\otimes_V K_2^j=A_1[K_1]\otimes_V A_2[K_2]$,
because the fractional canonical ideals contain $1$ and are integral over their respective rings.
Hence by Lemma~\ref{length}
\begin{align*}
\ell_A(K/A)&=\lambda_2\ell_{A_1}(K_1/A_1)+\lambda_1\ell_{A_2}(K_2/A_2),\\
\ell_A(A[K]/K)&=\lambda_2\ell_{A_1}(A_1[K_1]/K_1)
+\lambda_1\ell_{A_2}(A_2[K_2]/K_2).
\end{align*}
Suppose first that neither $A_1$ nor $A_2$ is Gorenstein.
Applying Lemma~\ref{crit} to $A_1$ and $A_2$, we obtain
\begin{align*}
\ell_A(K/A)
&\leq(r_1-1)\lambda_2\ell_{A_1}(A_1[K_1]/K_1)
+(r_2-1)\lambda_1\ell_{A_2}(A_2[K_2]/K_2)\\
&\leq(\max\{r_1,r_2\}-1)\ell_A(A[K]/K)\\
&<(r_1r_2-1)\ell_A(A[K]/K),
\end{align*}
since $r_1,r_2\geq2$ and $A_i[K_i]\ne K_i$ for $i=1,2$.
Thus $A$ is not a GGL ring.

Suppose next that $A_1$ is Gorenstein. Then $K_1=A_1$ and $\rtype(A)=r_2$.
By Lemma~\ref{crit}, $A$ is a GGL ring if and only if
\[
\lambda_1\ell_{A_2}(K_2/A_2)
=(r_2-1)\lambda_1\ell_{A_2}(A_2[K_2]/K_2).
\]
Cancelling $\lambda_1$, we see that this is equivalent to $A_2$ being a GGL ring.
\end{proof}

The following is an immediate consequence of Theorem~\ref{goto}.
\begin{cor}\label{agl}
Suppose that $\lambda_1,\lambda_2>1$. Then $A$ is almost Gorenstein if and only if $A$ is Gorenstein.
\end{cor}
\begin{proof}
Suppose that $A$ is almost Gorenstein but not Gorenstein. Then $A$ is a $1$-Goto ring.
By Theorem~\ref{goto}, $A_i$ is an $n_i$-Goto ring for some integer $n_i\geq0$ $(i=1,2)$ and $\lambda_2n_1+\lambda_1n_2=1$, which is impossible.
\end{proof}

\begin{rem}\label{trace}
There are other generalizations of Gorenstein rings in terms of the trace of the canonical module.
Let $(R,\m)$ be a Cohen--Macaulay local ring possessing the canonical module $\K_R$.
Recall that the trace $\operatorname{tr}_R(\K_R)$ of $\K_R$ is the sum of the images of all $R$-linear maps from $\K_R$ to $R$ and defines the non-Gorenstein locus of $R$ \cite[Lemma~2.1]{HHS}.
We say that $R$ is nearly Gorenstein if $\m\subseteq\operatorname{tr}_R(\K_R)$ \cite[Definition~2.2]{HHS}, while $R$ is called a canonical trace radical ring if $\operatorname{tr}_R(\K_R)$ is a radical ideal \cite[Definition~3.2 and Proposition~3.3]{M}.

Notice that if $\dim R=1$ and $R$ is generically Gorenstein, then $R$ is nearly Gorenstein if and only if $R$ is a canonical trace radical ring.
Indeed, in this case $\operatorname{tr}_R(\K_R)$ is either $R$ or an $\m$-primary ideal.

We now return to the setting at the beginning of this section.
Here $A$ is generically Gorenstein since the fractional canonical ideal $K$ in Lemma~\ref{can} becomes $Q(A)$ upon inverting $x$.
Suppose that $\lambda_1,\lambda_2>1$.
Then, as in Corollary~\ref{agl}, $A$ is nearly Gorenstein if and only if $A$ is Gorenstein.
To see this, suppose that $A$ is nearly Gorenstein.
By \cite[Theorem~1.2]{DKT}, the ring $A/xA=(A_1/a_1A_1)\otimes_k(A_2/a_2A_2)$ is also nearly Gorenstein.
Since the canonical module of a finite-dimensional local $k$-algebra with residue field $k$ is its $k$-dual, we have $\K_{A/xA}\cong\K_{A_1/a_1A_1}\otimes_k\K_{A_2/a_2A_2}$.
Hence, by \cite[Proposition~4.1(ii)]{HHS}, the canonical trace of $A/xA$ is the tensor product of the two canonical traces.
Now, since $\lambda_1,\lambda_2>1$, we may choose $0\ne b_i\in\m_i/a_iA_i$ for $i=1,2$.
Since $b_1\otimes1$ and $1\otimes b_2$ belong to the canonical trace of $A/xA$, we see that both canonical traces contain $1$. Hence both factors are Gorenstein, and so are their tensor product and $A$.
\end{rem}

\section{Applications}\label{apps}
We now apply Theorems~\ref{goto} and \ref{ggl} over a formal power series ring.
Let $V=k[[x]]$.

Let $H$ be a numerical semigroup.
For $0<a\in H$, let $\Ap(H,a)=\{h\in H\mid h-a\notin H\}$, which is called the Ap\'ery set of $H$ with respect to $a$.
Since this set consists of the least elements of $H$ in the residue classes modulo $a$, we have
$k[[H]]=\bigoplus_{h\in\Ap(H,a)}k[[t^a]]t^h$.
We use this decomposition to determine the ranks in both constructions below.

Let $F(H)=\max(\Z\setminus H)$ be the Frobenius number of $H$ and let
$$\operatorname{PF}(H)=\{c\in\Z\setminus H\mid c+h\in H\text{ for all }0<h\in H\}$$
denote the set of pseudo-Frobenius numbers of $H$.
Let $T=k[[H]]$. By \cite[Example~(2.1.9)]{GW}, the graded canonical module of $k[t^h\mid h\in H]$ is generated by the elements $t^{-c}$ with $c\in\operatorname{PF}(H)$.
Multiplying by $t^{F(H)}$ and passing to the completion at the homogeneous maximal ideal, we see that
$\sum_{c\in\operatorname{PF}(H)}Tt^{F(H)-c}$ is a fractional canonical ideal of $T$ and $\rtype(T)=\#\operatorname{PF}(H)$ (see also \cite[Section~6]{CGKM}).
Hence $T$ is Gorenstein if and only if $\operatorname{PF}(H)$ is a singleton. In this case, $H$ is said to be symmetric.

\noindent\textbf{Gluing of numerical semigroups.} Let $H_1$ and $H_2$ be numerical semigroups and choose relatively prime positive integers $\lambda_1\in H_1$ and $\lambda_2\in H_2$.
Assume that $\lambda_i$ is not a minimal generator of $H_i$ for $i=1,2$.
We call $H=\{\lambda_2h_1+\lambda_1h_2\mid h_i\in H_i\}$ the gluing of $H_1$ and $H_2$ with respect to $\lambda_1,\lambda_2$.
For $i=1,2$, put $A_i=k[[H_i]]\subseteq k[[t_i]]$ and let $x\in V$ act as $t_i^{\lambda_i}$.
We make $k[[H]]$ a $V$-algebra by $x\mapsto t^{\lambda_1\lambda_2}$.

\begin{prop}\label{glue}
We have an isomorphism $A_1\otimes_V A_2\cong k[[H]]$ of $V$-algebras.
\end{prop}
\begin{proof}
The substitutions $t_1\mapsto t^{\lambda_2}$ and $t_2\mapsto t^{\lambda_1}$ induce $V$-algebra homomorphisms $A_i\to k[[H]]$. Hence we have a homomorphism
$A_1\otimes_V A_2\longrightarrow k[[H]]$, $f\otimes g\longmapsto f(t^{\lambda_2})g(t^{\lambda_1})$.
Its image contains $t^h$ for every $h\in H$, in particular for $h\in\Ap(H,\lambda_1\lambda_2)$.
Thus the map is surjective and hence bijective, since both sides are free of rank $\lambda_1\lambda_2$ over $V$.
\end{proof}

We now recover the first result of Taki stated in the introduction and determine when $k[[H]]$ is a GGL ring.

\begin{cor}\label{cg}
With the above notation, the following assertions hold true.
\begin{enumerate}[\rm(1)]
\item $k[[H]]$ is Goto if and only if both $k[[H_1]]$ and $k[[H_2]]$ are Goto.
Moreover, if $k[[H_i]]$ is $n_i$-Goto for $i=1,2$, then $k[[H]]$ is $(\lambda_2n_1+\lambda_1n_2)$-Goto.
\item $k[[H]]$ is GGL if and only if, after interchanging the indices if necessary, $k[[H_1]]$ is Gorenstein and $k[[H_2]]$ is GGL.
\end{enumerate}
\end{cor}
\begin{proof}
Since $\rank_V A_i=\lambda_i$ for $i=1,2$, both assertions follow from Proposition~\ref{glue} and Theorems~\ref{goto} and~\ref{ggl}.
\end{proof}

\begin{rem}
Corollary~\ref{agl} and Remark~\ref{trace} recover the results of Nari \cite[Theorem~6.7]{N} and Moscariello and Strazzanti \cite[Proposition~3.1]{MS} on almost Gorenstein and nearly Gorenstein rings, respectively.

Furthermore, we recover the following characterization due to D'Anna and Strazzanti \cite[Theorem~4.1]{DS}.
The ring $k[[H]]$ is $2$-almost Gorenstein if and only if, after interchanging the indices if necessary, $\lambda_2=2$, $H_2=\N$ and $k[[H_1]]$ is almost Gorenstein but not Gorenstein.
To see this, suppose that $k[[H]]$ is $2$-almost Gorenstein.
Then, by Corollary~\ref{cg}(1), $k[[H_i]]$ is an $n_i$-Goto ring for $i=1,2$ and $\lambda_2n_1+\lambda_1n_2=2$.
Since $\lambda_1,\lambda_2>1$, we may assume that $\lambda_2=2$, $n_1=1$ and $n_2=0$.
Notice that $H_2=\N$, since $2$ is not a minimal generator of $H_2$.
The converse follows from Corollary~\ref{cg}(1).
\end{rem}

\noindent\textbf{Finite field extensions.} Let $H$ be a numerical semigroup and choose a positive element $a$ of $H$.
Let $L/k$ be a finite field extension of degree $r\geq2$, and choose a $k$-basis $\alpha_1=1,\alpha_2,\ldots,\alpha_r$ of $L$.
Set $T=k[[H]]$, $B=k+xL[[x]]$ and
\[
R=T[\alpha_2t^{a},\ldots,\alpha_rt^{a}]
\subseteq L[[t]].
\]
We make $T$ and $R$ into $V$-algebras by $x\mapsto t^{a}$ and regard $V$ as a subring of $B$.

\begin{prop}\label{field}
We have an isomorphism $T\otimes_V B\cong R$ of $V$-algebras.
\end{prop}
\begin{proof}
We have $B=V\oplus\bigoplus_{i=2}^r V\alpha_ix$ and
$R=T\oplus\bigoplus_{i=2}^r T\alpha_i t^{a}$.
To see the latter equality, notice that $(\alpha_i t^a)(\alpha_j t^a)\in Lt^{2a}\subseteq T+\sum_{\ell=2}^r T\alpha_\ell t^a$, since $t^a\in T$.
Hence the right-hand side is closed under multiplication. The sum is direct by linear independence.
The inclusion $T\subseteq R$ and the substitution $x\mapsto t^{a}$ on $B$ induce a homomorphism of $V$-algebras
$T\otimes_V B\longrightarrow R$, $f(t)\otimes g(x)\longmapsto f(t)g(t^{a})$.
It follows from the above decompositions that this map is an isomorphism.
\end{proof}

We next determine a fractional canonical ideal of $B$.
\begin{prop}\label{second}
With the above notation,
$J=\sum_{i=1}^{r-1}B\alpha_i$
is a fractional canonical ideal of $B$.
Moreover, $B$ is Gorenstein if $r=2$, whereas $B$ is a $1$-Goto ring if $r\geq3$.
\end{prop}
\begin{proof}
Put $W=\sum_{i=1}^{r-1}k\alpha_i$ and let $\m=xL[[x]]$ be the maximal ideal of $B$.
Since $1\in W$, we have $B\subseteq J=W+\m\subseteq L[[x]]=\overline B$.
Hence $J$ is a faithful maximal Cohen--Macaulay $B$-module.
Therefore, by \cite[Proposition~3.3.13]{BH}, it suffices to show that $\rtype_B(J)=1$, where $\rtype_B(J)$ denotes the Cohen--Macaulay type of the $B$-module $J$.

Now $\m^2\subseteq xJ=xW+\m^2\subsetneq\m$, while $u\m=\m$ for every $u\in J\setminus\m$, since $u$ is a unit of $L[[x]]$.
Therefore $xJ:_J\m=\m$, so that
$\rtype_B(J)=\ell_B(\m/xJ)=\dim_k(L/W)=1$.

In particular, if $r=2$, then $J=B$ and hence $B$ is Gorenstein.
Suppose now that $r\geq3$. If $W^2\ne L$, then $W^2=W$, since $W\subseteq W^2$ and $\dim_k W=r-1$.
Then $W$ is a finite-dimensional $k$-subalgebra of the field $L$, hence a field. This is impossible since $r-1$ does not divide $r$.
Consequently, $W^2=L$, so that
$J^2=W^2+\m=L[[x]]=J^3$ and $\ell_B(J^2/J)=\dim_k(L/W)=1$.
Hence $B$ is $1$-Goto.
\end{proof}

As mentioned in the introduction, Taki showed in his master's thesis that if $L/k$ is a quadratic extension and $T$ is an $n$-Goto ring, then $R$ is a $2n$-Goto ring.
In the following corollary we extend this formula to arbitrary finite extensions of degree $r\geq2$ and determine when $R$ is a GGL ring.
\begin{cor}\label{cf}
With the above notation, the following assertions hold true.
\begin{enumerate}[\rm(1)]
\item $R$ is Goto if and only if $T$ is Goto. Moreover, if $T$ is $n$-Goto, then $R$ is $2n$-Goto for $r=2$ and $(rn+a)$-Goto for $r\geq3$.
\item If $r=2$, then $R$ is GGL if and only if $T$ is GGL.
If $r\geq3$, then $R$ is GGL if and only if $T$ is Gorenstein.
\end{enumerate}
\end{cor}
\begin{proof}
(1) Since $\rank_V T=a$ and $\rank_V B=r$, the assertion follows from Theorem~\ref{goto} and Propositions~\ref{field} and~\ref{second}.

(2) By Proposition~\ref{second}, $B$ is Gorenstein if $r=2$, whereas for $r\geq3$ it is a non-Gorenstein almost Gorenstein ring and hence a GGL ring.
The assertion now follows from Theorem~\ref{ggl}.
\end{proof}

We now present two examples considered by Taki.

\begin{ex}
Let $H=\langle3,4,5\rangle$ and $T=\mathbb Q[[H]]$.
Since $\operatorname{PF}(H)=\{1,2\}$ and $F(H)=2$, a fractional canonical ideal of $T$ is $T+Tt$.
Its square is $\mathbb Q[[t]]=(T+Tt)\oplus\mathbb Q t^2$ as a $\mathbb Q$-vector space.
Hence $T$ is a $1$-Goto ring and therefore a non-Gorenstein GGL ring.
Taking $a=3$ in Corollary~\ref{cf}, we see that
\[
\mathbb Q[[t^3,t^4,t^5,\sqrt{2}\,t^3]]
\quad\text{and}\quad
\mathbb Q[[t^3,t^4,t^5,\sqrt[3]{2}\,t^3,\sqrt[3]{4}\,t^3]]
\]
are $2$-Goto and $6$-Goto, respectively.
Moreover, only the first ring is GGL.
\end{ex}

\begin{rem}
We return to the notation of Corollary~\ref{cf}. In particular, $T=k[[H]]$.
Corollary~\ref{cf}(1) corrects the last assertion of
\cite[Example 3.12]{E}.
Let $\m_T$ denote the maximal ideal of $T$ and set $y_i=\alpha_i t^a$ for $2\leq i\leq r$. By the decomposition in the proof of Proposition~\ref{field}, the images of $1,y_2,\ldots,y_r$ form a $k$-basis of $R/\m_T R$. Since $y_i y_j\in t^aR\subseteq\m_T R$, we obtain
$$
 R/\m_T R\cong k[Y_2,\ldots,Y_r]/(Y_2,\ldots,Y_r)^2.
$$
Thus the socle of the closed fiber has dimension $r-1$ over $k$.
The assumption that the closed fiber is Gorenstein in \cite[Theorem 3.8]{E} is therefore satisfied precisely when $r=2$.
On the other hand, Corollary~\ref{cf}(1) shows that if $T$ is almost Gorenstein but not Gorenstein and $r\ge 3$, then $R$ is $(r+a)$-Goto, even when $r$ is prime.

The conclusion of \cite[Example 3.12]{E} can nevertheless be recovered by adjoining a single element.
Suppose that $L=k(\theta)$ is a finite simple field extension of degree $r\ge2$, and set
$$
S=T[\theta t^a]\subseteq L[[t]].
$$
Then $S$ is a free $T$-module of rank $r$, and
$$
S/\m_T S\cong k[X]/(X^r).
$$
Since the closed fiber is Gorenstein, \cite[Theorem 3.8]{E} yields that
$S$ is $r$-Goto if and only if $T$ is almost Gorenstein but not Gorenstein.
Notice that if $r$ is prime, then $L=k(\theta)$ for every $\theta\in L\setminus k$. 
Thus, the conclusion of \cite[Example 3.12]{E} remains valid with this modified construction.
\end{rem}

\section*{Acknowledgments}
The authors would like to thank Kenjiro Taki for helpful discussions.

\end{document}